\documentclass[11pt,a4paper]{article}
\usepackage[margin=1in]{geometry}
\usepackage{amsmath,amssymb,amsthm,bbm}
\usepackage{tikz}
\usetikzlibrary{decorations.pathreplacing}
\usepackage[colorlinks,linkcolor=blue,citecolor=blue,urlcolor=blue]{hyperref}

\newtheorem{theorem}{Theorem}[section]
\newtheorem{lemma}[theorem]{Lemma}
\newtheorem{proposition}[theorem]{Proposition}
\numberwithin{equation}{section}

\newcommand{\bs}[1]{\boldsymbol{#1}}
\newcommand{\E}{\mathbb{E}}
\renewcommand{\P}{\mathbb{P}}
\newcommand{\N}{\mathbb{N}}
\newcommand{\Bin}{\mathrm{Bin}}
\newcommand{\bL}{\bs{L}}
\newcommand{\bK}{\bs{K}}
\newcommand{\bk}{\bs{k}}
\newcommand{\ba}{\bs{a}}
\newcommand{\be}{\mathbf{e}}
\newcommand{\bone}{\bs{1}}
\newcommand{\indic}[1]{\mathbbm{1}_{#1}}
\title{Monotonicity of Multiple-Cover Times\\ under Uniform Speed-Up}
\author{Mark Holmes\thanks{School of Mathematics and Statistics, The University
of Melbourne, Australia.}
\and
Yuval Peres\thanks{Beijing Institute of Mathematical Sciences and
Applications, Beijing, China.}}
\date{15 November 2026}

\begin{document}
\maketitle

\begin{abstract}
Let $P$ be an irreducible transition matrix on a finite state space $V$, and
for $0<q\le 1$ let $P_q=(1-q)I+qP$ be the lazy chain that stays put with
probability $1-q$ at each step (and otherwise makes a transition according to $P$). Fix positive integers $L_v$, $v\in V$, and
consider the first time at which every state $v$ has been visited at least
$L_v$ times by the $P_q$-chain, where each time unit spent at a state,
including holds, counts as a visit. Holding at a state is a cheap way to
accumulate visits there, so it is not clear how this time depends on $q$. We
prove that its expectation is strictly decreasing in $q$ whenever $|V|\ge 2$.
The same is true in continuous time: if all jump rates of a finite irreducible
chain are multiplied by $c$, then the expected time until the occupation time
of each state $v$ reaches a given level $a_v$ is strictly decreasing in $c$.
Both results follow from an inequality for the original chain, which we prove
using the exchangeability of excursions. Examples with two states show that
the time for the lazy chain need not be stochastically monotone in $q$, and
that the expectation can increase when the speed-up is not uniform in space or
in time.
\end{abstract}

\section{Introduction}
\label{sec:intro}
Let $V$ be a finite set and let $P$ be an irreducible transition matrix on
$V$. For $0<q\le 1$ consider the lazy version of $P$,
\[
P_q=(1-q)I+qP .
\]
A chain with transition matrix $P_q$ takes a step according to $P$ with
probability $q$ and stays where it is with probability $1-q$, independently at
each time. Let $Y=(Y_t)_{t\ge 0}$ be such a chain and let
\[
\ell_t(v)=\#\{0\le s\le t:\ Y_s=v\}
\]
be the number of visits to $v$ by time $t$. Every time unit spent at $v$ is
counted here, so the starting state receives a visit at time $0$, and a hold
at $v$ is another visit to $v$. Given a vector $\bL=(L_v)_{v\in V}$ of positive
integers, let
\[
\tau_{\bL}(q)=\min\{t\ge 0:\ \ell_t(v)\ge L_v\ \text{ for all } v\in V\}
\]
be the first time by which each state $v$ has been visited at least $L_v$
times. If $L_v=L$ for all $v$ this is the $L$-cover time of $Y$, and $L=1$
gives the usual cover time. We write $\P_x$ and $\E_x$ for probabilities and
expectations when the chain starts at $x$, and $\N=\{1,2,\dots\}$.

How does $\tau_{\bL}(q)$ depend on $q$? For the cover time the answer is easy.
A hold never leads to a new state, so the lazy chain is the $P$-chain run on a
slower clock, and
\[
\E_x[\tau_{\bone}(q)]=\frac1q\,\E_x[\tau_{\bone}(1)],
\]
where $\bone$ is the vector with all entries equal to $1$. When some $L_v$ is
larger than $1$ the question is more delicate, because a hold at $v$ is itself
a visit to $v$. If $v$ still needs visits, then holding there is the cheapest
way to get one, while a step of $P$ may take the chain on a long excursion
before it returns to $v$. Decreasing $q$ therefore slows the chain down but
makes each visit of the underlying $P$-chain worth more, and it is not obvious
which effect dominates. Our first result is that the slower chain always takes
longer on average.

\begin{theorem}\label{thm:discrete}
Let $P$ be an irreducible transition matrix on a finite set $V$ with
$|V|\ge 2$, and let $\bL\in\N^V$. Then for every $x\in V$ the function
\[
q\mapsto \E_x[\tau_{\bL}(q)]
\]
is strictly decreasing on $(0,1]$. The same holds for
$\max_{x\in V}\E_x[\tau_{\bL}(q)]$.
\end{theorem}

For the graph consisting of a single edge, Staite~\cite{Staite} found an
explicit formula for the expected $L$-cover time of the lazy walk and proved
that it is monotone in $q$, for every $L$.

There is a continuous-time version of Theorem~\ref{thm:discrete}, in which the
number of visits is replaced by the occupation time, and the amount of time
required at each state can be an arbitrary positive number. Let $Q$ be the
generator of an irreducible continuous-time Markov chain on $V$. For $c>0$ let
$Z^{(c)}$ be the chain with generator $cQ$, in which all the jump rates are
multiplied by $c$, and let
\[
\ell^{(c)}_t(v)=\int_0^t 
\indic{\{Z^{(c)}_s=v\}}\,ds
\]
be the time that it spends at $v$ up to time $t$. For
$\ba=(a_v)_{v\in V}\in(0,\infty)^V$ define
\[
\theta_{\ba}(c)=\inf\{t\ge 0:\ \ell^{(c)}_t(v)\ge a_v\ \text{ for all } v\in V\}.
\]

\begin{theorem}\label{thm:cont}
Let $Q$ be the generator of an irreducible Markov chain on a finite set $V$
with $|V|\ge 2$, and let $\ba\in(0,\infty)^V$. Then for every $x\in V$ the
function $c\mapsto \E_x[\theta_{\ba}(c)]$ is strictly decreasing on
$(0,\infty)$. The same holds for $\max_{x\in V}\E_x[\theta_{\ba}(c)]$.
\end{theorem}

If $V$ consists of a single state $x$, then $\tau_{\bL}(q)=L_x-1$ and
$\theta_{\ba}(c)=a_x$ do not depend on $q$ and $c$. Note that reversibility is
not assumed in either theorem.

The theorems cannot be strengthened in two natural directions. First, they
are statements about expectations only. The time $\tau_{\bL}(q)$ is in general
not stochastically decreasing in $q$, so Theorem~\ref{thm:discrete} cannot be
proved by coupling the chains for two values of $q$ in such a way that the
faster one never finishes after the slower one; see Section~\ref{sec:nodom}.
Second, it
matters that the chain is sped up by the same factor at all states and at all
times. In Sections~\ref{sec:state}--\ref{sec:cont} we give examples with two
states in which the expected time goes up when the holding probability is
decreased at some of the states, or at some of the times, and also when all
the jump rates of a continuous-time chain are increased, but not by the same
factor.

\medskip
\noindent\textbf{Outline of the proof.}
Write the lazy chain as $Y_t=X_{N_t}$, where $X$ is a chain with transition
matrix $P$ and $N_t$ is the number of $P$-steps taken by time $t$. Each visit
of $X$ to $v$ lasts a geometric number of time units, and it follows that the
number $K_v$ of visits that $X$ must pay to $v$ before $Y$ has visited $v$ at
least $L_v$ times satisfies $K_v-1\sim\Bin(L_v-1,q)$. Moreover, the variables
$K_v$ are independent of each other and of $X$. This leads to the identity
\[
q\,\E_x[\tau_{\bL}(q)]=\E[f_x(\bK)],
\]
where $f_x(\bk)$ denotes the expected time for $X$ to visit every state $v$ at
least $k_v$ times (Proposition~\ref{prop:clock}). The law of $\bK$ depends on
$q$ in a simple way, and differentiating in $q$ we find that
\[
\frac{d}{dq}\,\E_x[\tau_{\bL}(q)]
=-\frac{1}{q^2}\,\E\Bigl[f_x(\bK)-\sum_{v\in V}(K_v-1)\,\Delta_v f_x(\bK)\Bigr],
\]
where $\Delta_v f_x(\bk)$ is the expected time that is saved when the
requirement $k_v$ is lowered by one (the terms with $K_v=1$ vanish).
Theorem~\ref{thm:discrete} thus reduces to the inequality
\[
\sum_{v\in V}(k_v-1)\,\Delta_v f_x(\bk)\ \le\ f_x(\bk),
\]
which is Lemma~\ref{lem:self}. The reason for it is the following. Lowering
the requirement at $v$ makes a difference only if $v$ is the state whose
requirement is fulfilled last, and then it saves at most the last of the
$k_v-1$ excursions of $X$ from $v$. These excursions are exchangeable, so the
last one takes on average a fraction $1/(k_v-1)$ of the time that all of them
take together. In continuous time the same argument works, with Poisson
variables in place of binomial ones.

\medskip
\noindent\textbf{Related work.}
Cover times of finite Markov chains have been studied for a long time; see
Matthews~\cite{Matthews} and \cite[Chapter~11]{LP} for background. Winkler and
Zuckerman~\cite{WZ} considered the time needed for a random walk on a graph to
visit every vertex many times. They introduced the \emph{blanket time}, the
first time at which every vertex has been visited at least a constant fraction
of the number of times predicted by the stationary distribution, and
conjectured that its expectation is bounded by a constant multiple of the
cover time. This was proved by Ding, Lee and Peres~\cite{DLP}. Chan, Ding and
Li~\cite{CDL} introduced the $k$-cover time, which is the expected time to
visit every state at least $k$ times, and used it to bound the number of
samples needed to learn or test a Markov chain from a single trajectory.
Ding~\cite[Chapter~3]{Ding} bounds the additional time needed to cover a graph
a second time after the first cover.

Theorems~\ref{thm:discrete} and~\ref{thm:cont} say that a uniform speed-up
always helps. Other natural modifications of a chain can hurt: Barlow, Ding,
Nachmias and Peres~\cite{BDNP} showed that adding an edge to a graph can
increase the cover time, though by a factor of at most $4$. Cover times of
walks whose transition rule varies with time were studied in
\cite{AKL,HSS}; see also~\cite{GPZ}, where the holding probabilities of a
random walk on $\mathbb{Z}$ are chosen by a controller.

\medskip
\noindent\textbf{Organization.}
Section~\ref{sec:holding} contains the representation of the lazy chain in
terms of holding times. The key inequality is proved in
Section~\ref{sec:ineq}, and the two theorems in Section~\ref{sec:proofs}. The
examples are in Section~\ref{sec:examples}.

\section{Holding times}\label{sec:holding}

In this section and the next two, $X=(X_n)_{n\ge 0}$ is a Markov chain on
$V$ with irreducible transition matrix $P$, started at $x$, and we assume that
$|V|\ge 2$. For $v\in V$ and $j\ge 1$ let $S_v(j)$ be the time of the $j$-th
visit of $X$ to $v$, where a visit at time $0$ is counted. For
$\bk=(k_v)_{v\in V}\in\N^V$ define
\begin{equation}\label{eq:sigma}
\sigma(\bk)=\max_{v\in V}S_v(k_v)\qquad\text{and}\qquad
f_x(\bk)=\E_x[\sigma(\bk)].
\end{equation}
Thus $\sigma(\bk)$ is the first time by which $X$ has visited every state $v$
at least $k_v$ times, and $\sigma(\bL)=\tau_{\bL}(1)$ in the notation of the
introduction. To see that $f_x$ is finite, let $T_v^+=\min\{n\ge 1: X_n=v\}$
and $\kappa=\max_{u,v\in V}\E_u[T_v^+]$, which is finite because $V$ is finite
and $P$ is irreducible. The strong Markov property gives
$\E_x[S_v(j)]\le j\kappa$, and since $\sigma(\bk)\le\sum_v S_v(k_v)$ we obtain
\begin{equation}\label{eq:linear}
f_x(\bk)\le \kappa\sum_{v\in V}k_v .
\end{equation}

The next proposition relates the expectations in Theorems~\ref{thm:discrete}
and~\ref{thm:cont} to the function $f_x$. For the continuous-time statement we
let $\gamma=\max_{v\in V}|Q(v,v)|$, which is positive, and take
$P=I+Q/\gamma$. This is an irreducible transition matrix on $V$.

\begin{proposition}\label{prop:clock}
\textup{(i)} Let $0<q\le 1$ and $\bL\in\N^V$. Let $\bK=(K_v)_{v\in V}$ be a
random vector with independent coordinates such that $K_v-1$ has the binomial
distribution with parameters $L_v-1$ and $q$. Then
\begin{equation}\label{eq:clock-d}
q\,\E_x[\tau_{\bL}(q)]=\E[f_x(\bK)].
\end{equation}

\textup{(ii)} Let $c>0$ and $\ba\in(0,\infty)^V$, and let $P=I+Q/\gamma$ as
above. Let $\bK=(K_v)_{v\in V}$ be a random vector with independent
coordinates such that $K_v-1$ has the Poisson distribution with mean
$c\gamma a_v$. Then
\begin{equation}\label{eq:clock-c}
c\gamma\,\E_x[\theta_{\ba}(c)]=\E[f_x(\bK)].
\end{equation}
\end{proposition}

\begin{figure}[t]
\centering
\begin{tikzpicture}[x=1cm,y=1cm]
\foreach \t/\s in {0/A,1/A,2/B,3/A,4/A,5/A,6/B,7/B}{
  \draw (\t-0.5,-0.35) rectangle (\t+0.5,0.35);
  \node at (\t,0) {$\s$};
  \node at (\t,-0.7) {\small $\t$};
}
\node at (-1.2,0) {$Y_t$};
\node at (-1.2,-0.7) {\small $t$};
\draw[decorate,decoration={brace,amplitude=5pt}] (-0.45,0.5) -- (1.45,0.5)
  node[midway,above=6pt] {\small $H_0=2$};
\draw[decorate,decoration={brace,amplitude=5pt}] (1.55,0.5) -- (2.45,0.5)
  node[midway,above=6pt] {\small $H_1=1$};
\draw[decorate,decoration={brace,amplitude=5pt}] (2.55,0.5) -- (5.45,0.5)
  node[midway,above=6pt] {\small $H_2=3$};
\draw[decorate,decoration={brace,amplitude=5pt}] (5.55,0.5) -- (7.45,0.5)
  node[midway,above=6pt] {\small $H_3=2$};
\end{tikzpicture}
\caption{The lazy chain $Y$ when $X$ begins with $A,B,A,B$ and the first four
holding times are $2,1,3,2$. If $L_A=4$ and $L_B=2$, then $K_A=K_B=2$ and
$\tau_{\bL}(q)=6$. At time $6$ the chain $X$ has made three steps, and indeed
$\sigma(\bK)=\max\{S_A(2),S_B(2)\}=3$.}
\label{fig:holding}
\end{figure}
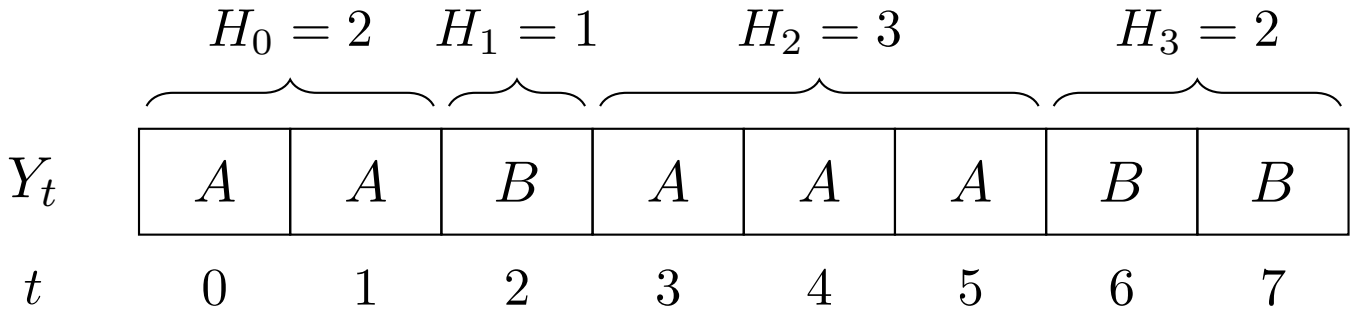

By \eqref{eq:linear}, the right-hand sides of \eqref{eq:clock-d} and
\eqref{eq:clock-c} are finite. In the proof we will construct $\bK$ on the
same probability space as $X$, independently of $X$, in such a way that the
chain $X$ has made exactly $\sigma(\bK)$ steps when the lazy chain completes
its task. Figure~\ref{fig:holding} illustrates the construction.

\begin{proof}[Proof of Proposition~\ref{prop:clock}]
(i) Let $\xi_1,\xi_2,\dots$ be i.i.d.\ Bernoulli($q$) random variables that
are independent of $X$, and let $N_t=\xi_1+\dots+\xi_t$ and $Y_t=X_{N_t}$ for
$t\ge 0$. Then $Y$ is a Markov chain with transition matrix $P_q$ started at
$x$, and we define $\tau=\tau_{\bL}(q)$ in terms of this chain. Since $X$
visits every state infinitely often, $\tau<\infty$ almost surely.

For $n\ge 0$ let $H_n=\#\{t\ge 0: N_t=n\}$ be the number of time units that
$Y$ spends at $X_n$ before the next step of $X$. The holding times
$H_0,H_1,\dots$ are i.i.d.\ with $\P(H_n=h)=(1-q)^{h-1}q$ for $h\ge 1$, and
they are independent of $X$. During the $j$-th visit of $X$ to $v$, the chain
$Y$ makes $H_{S_v(j)}$ visits to $v$. Hence the number of visits to $v$ that
$X$ has to make before $Y$ has visited $v$ at least $L_v$ times is
\[
K_v=\min\bigl\{k\ge 1:\ H_{S_v(1)}+\dots+H_{S_v(k)}\ge L_v\bigr\},
\]
and the $L_v$-th visit of $Y$ to $v$ occurs at a time $t$ with
$N_t=S_v(K_v)$. As $N_t$ is nondecreasing in $t$, taking the maximum over $v$
gives
\begin{equation}\label{eq:Ntau}
N_\tau=\max_{v\in V}S_v(K_v)=\sigma(\bK).
\end{equation}

We now check that $\bK=(K_v)_{v\in V}$ has the law described in the statement
and is independent of $X$. The indices $S_v(j)$, for $v\in V$ and $j\ge 1$, are
distinct and are determined by $X$. Therefore, conditionally on $X$, the
variables $H_{S_v(j)}$ are i.i.d.\ with the same geometric law as $H_0$. It
follows that the whole array $(H_{S_v(j)})_{v\in V,\,j\ge 1}$ is independent
of $X$ and has i.i.d.\ entries, and in particular the variables $K_v$ are
independent of each other and of $X$. To find the law of $K_v$, think of
$H_{S_v(1)},H_{S_v(2)},\dots$ as the gaps between successive points of a
renewal process on $\{1,2,\dots\}$. Since the gaps are geometric, each integer
is a renewal point with probability $q$, independently of the others, and
$K_v-1$ is the number of renewal points in $\{1,\dots,L_v-1\}$. So $K_v-1$ is
binomial with parameters $L_v-1$ and $q$.

It remains to compute $\E_x[N_\tau]$. Let $\mathcal{F}_t$ be the
$\sigma$-field generated by $X$ and $\xi_1,\dots,\xi_t$. Then $\tau$ is a
stopping time with respect to $(\mathcal{F}_t)$, so the event $\{\tau\ge t\}$
is in $\mathcal{F}_{t-1}$ and is independent of $\xi_t$. Consequently
\[
\E_x[N_\tau]=\sum_{t\ge 1}\E_x\bigl[\xi_t\mathbf{1}_{\{\tau\ge t\}}\bigr]
=q\sum_{t\ge 1}\P_x(\tau\ge t)=q\,\E_x[\tau].
\]
On the other hand, \eqref{eq:Ntau} and the independence of $\bK$ and $X$ give
$\E_x[N_\tau]=\E_x[\sigma(\bK)]=\E[f_x(\bK)]$. This proves \eqref{eq:clock-d}.

\medskip
(ii) Let $(N_t)_{t\ge 0}$ be a Poisson process of rate $c\gamma$ which is
independent of $X$, and let $Z_t=X_{N_t}$. Then $Z$ is a continuous-time
Markov chain with generator $c\gamma(P-I)=cQ$, started at $x$. This is the
usual uniformization~\cite{Jensen}, and we define $\theta=\theta_{\ba}(c)$ in
terms of $Z$. For $n\ge 0$ let $H_n$ be the length of the time interval on
which $N_t=n$. The variables $H_0,H_1,\dots$ are i.i.d.\ exponential with rate
$c\gamma$ and are independent of $X$. Let
\[
K_v=\min\bigl\{k\ge 1:\ H_{S_v(1)}+\dots+H_{S_v(k)}\ge a_v\bigr\}.
\]
As in part (i), the variables $K_v$ are independent of each other and of $X$,
and $K_v-1$ is the number of points in $[0,a_v]$ of a Poisson process of rate
$c\gamma$, so it is Poisson with mean $c\gamma a_v$. Almost surely none of
the sums $H_{S_v(1)}+\dots+H_{S_v(k)}$ is equal to $a_v$. Hence the occupation
time of $v$ reaches $a_v$ in the interior of the time interval on which
$N_t=S_v(K_v)$, and as before we get $N_\theta=\sigma(\bK)$ almost surely.

Finally, $N_t-c\gamma t$ is a martingale with respect to the filtration
generated by $X$ and $(N_s)_{s\le t}$, and $\theta$ is a stopping time for
this filtration. Optional stopping at the bounded time $\theta\wedge t$ gives
$\E_x[N_{\theta\wedge t}]=c\gamma\,\E_x[\theta\wedge t]$, and letting
$t\to\infty$ we obtain $\E_x[N_\theta]=c\gamma\,\E_x[\theta]$ by monotone
convergence. Since $\E_x[N_\theta]=\E[f_x(\bK)]$, this is \eqref{eq:clock-c}.
\end{proof}

\section{The key inequality}\label{sec:ineq}

We keep the notation of Section~\ref{sec:holding}; in particular $X$ is a
chain with transition matrix $P$ started at $x$, and $\sigma$ and $f_x$ are
defined in \eqref{eq:sigma}. Let $\be_v$ denote the $v$-th unit vector, and
for $\bk\in\N^V$ and $v\in V$ let
\[
\Delta_v f_x(\bk)=
\begin{cases}
f_x(\bk)-f_x(\bk-\be_v) & \text{if } k_v\ge 2,\\
0 & \text{if } k_v=1.
\end{cases}
\]
When $k_v\ge 2$, this is the expected time that is saved if the requirement
at $v$ is lowered by one.

\begin{lemma}\label{lem:self}
For every $\bk\in\N^V$,
\begin{equation}\label{eq:self}
\sum_{v\in V}(k_v-1)\,\Delta_v f_x(\bk)\ \le\ f_x(\bk).
\end{equation}
\end{lemma}

The idea of the proof is simple. Lowering the requirement at $v$ by one makes
a difference only if $v$ is the state whose requirement is fulfilled last, and
in that case it saves at most the last of the $k_v-1$ excursions from $v$ that
$X$ has completed by then. These excursions are exchangeable, so on average
the last one accounts for a fraction $1/(k_v-1)$ of their total length, and
this total is at most $\sigma(\bk)$. Hence the term for $v$ in
\eqref{eq:self} is at most the contribution to $f_x(\bk)$ from the event that
$v$ is last.

In the proof, for a random variable $\zeta$ and an event $G$ we write
$\E_x[\zeta;G]$ for $\E_x[\zeta\indic{G}]$.

\begin{proof}[Proof of Lemma~\ref{lem:self}]
Write $\sigma=\sigma(\bk)$, and let $W=X_\sigma$. The times $S_u(k_u)$,
$u\in V$, are almost surely finite, and they are distinct because
$X_{S_u(k_u)}=u$. So $W$ is the unique state at which the maximum in
\eqref{eq:sigma} is attained, that is, the state whose requirement is
fulfilled last.

Fix $v\in V$ with $k_v\ge 2$ and let $r=k_v-1$. For $i\ge 1$ let
$R_i=S_v(i+1)-S_v(i)$ be the length of the $i$-th excursion of $X$ from $v$.
We first compare $\sigma$ with
\[
\sigma(\bk-\be_v)=\max\Bigl\{S_v(r),\ \max_{u\neq v}S_u(k_u)\Bigr\}.
\]
If $W\neq v$, then the two times are equal. If $W=v$, then $\sigma=S_v(r+1)$
and $\sigma(\bk-\be_v)\ge S_v(r)$, so the difference is at most $R_r$. In both
cases
\begin{equation}\label{eq:incr}
\sigma(\bk)-\sigma(\bk-\be_v)\ \le\ R_r\indic{\{W=v\}} .
\end{equation}

Next we use the exchangeability of the excursions. For $u\neq v$ let $C_i(u)$
be the number of visits to $u$ during the $i$-th excursion from $v$, and let
$b_u$ be the number of visits to $u$ before time $S_v(1)$. By the strong
Markov property, the excursions are i.i.d.\ and are independent of the path of
$X$ up to time $S_v(1)$. Now $W=v$ if and only if every $u\neq v$ has been
visited at least $k_u$ times before time $S_v(k_v)=S_v(r+1)$, that is,
\[
\{W=v\}=\Bigl\{\,b_u+\sum_{i=1}^{r}C_i(u)\ge k_u\ \text{ for all } u\neq v\Bigr\}.
\]
This event is not affected by a permutation of the first $r$ excursions. So
$\E_x[R_i;\,W=v]$ is the same for all $i\in\{1,\dots,r\}$. Since
$R_1+\dots+R_r=S_v(k_v)-S_v(1)$, and $S_v(k_v)=\sigma$ on the event
$\{W=v\}$, it follows that
\[
r\,\E_x[R_r;\,W=v]=\E_x\bigl[S_v(k_v)-S_v(1);\,W=v\bigr]\ \le\ \E_x[\sigma;\,W=v].
\]
Taking expectations in \eqref{eq:incr} and multiplying by $r=k_v-1$, we
obtain
\[
(k_v-1)\,\Delta_v f_x(\bk)\ \le\ \E_x[\sigma;\,W=v].
\]
Finally we sum over all $v$ with $k_v\ge 2$. The events $\{W=v\}$ are
disjoint, so the right-hand sides add up to at most $\E_x[\sigma]=f_x(\bk)$,
and \eqref{eq:self} follows.
\end{proof}

\begin{figure}[t]
\centering
\begin{tikzpicture}[x=1.15cm,y=1cm]
\foreach \t/\s in {0/A,1/A,2/B,3/B,4/B,5/A}
  \node[draw,circle,inner sep=0pt,minimum size=6.5mm] (a\t) at (\t,0) {$\s$};
\foreach \t/\s in {0/A,1/B,2/B,3/B,4/A,5/A}
  \node[draw,circle,inner sep=0pt,minimum size=6.5mm] (b\t) at (\t,-2.1) {$\s$};
\foreach \t/\u in {0/1,1/2,2/3,3/4,4/5}{
  \draw (a\t) -- (a\u);
  \draw (b\t) -- (b\u);
}
\foreach \t in {0,...,5} \node at (\t,-2.85) {\small $\t$};
\node at (-1.1,-2.85) {\small time};
\node at (-1.1,0) {(a)};
\node at (-1.1,-2.1) {(b)};
\draw[decorate,decoration={brace,amplitude=4pt}] (0.05,0.5) -- (0.95,0.5)
  node[midway,above=5pt] {\small $R_1=1$};
\draw[decorate,decoration={brace,amplitude=4pt}] (1.05,0.5) -- (4.95,0.5)
  node[midway,above=5pt] {\small $R_2=4$};
\draw[decorate,decoration={brace,amplitude=4pt}] (0.05,-1.6) -- (3.95,-1.6)
  node[midway,above=5pt] {\small $R_1=4$};
\draw[decorate,decoration={brace,amplitude=4pt}] (4.05,-1.6) -- (4.95,-1.6)
  node[midway,above=5pt] {\small $R_2=1$};
\node[right] at (5.7,0) {$\sigma(3,1)=5,\quad \sigma(2,1)=2$};
\node[right] at (5.7,-2.1) {$\sigma(3,1)=5,\quad \sigma(2,1)=4$};
\end{tikzpicture}
\caption{Two paths that differ only in the order of the first two excursions
from $A$. Let $(k_A,k_B)=(3,1)$. In both paths $A$ is the last state to meet
its requirement, at time $5$. Lowering $k_A$ to $2$ saves three steps in (a)
and one step in (b). For the path (a) we have
$(k_A-1)\,[\sigma(3,1)-\sigma(2,1)]=6>5=\sigma(3,1)$.}
\label{fig:swap}
\end{figure}
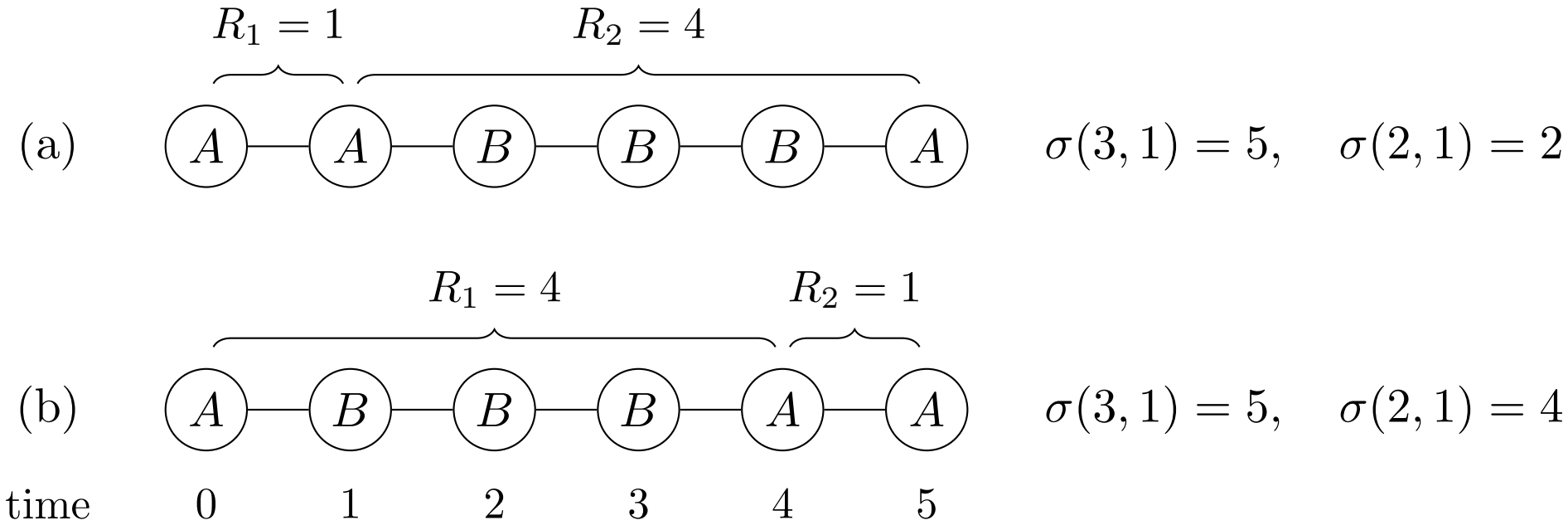

The inequality \eqref{eq:self} is a statement about expectations. It does not
hold path by path, that is, with $\sigma(\bk)$ in place of $f_x(\bk)$ and
$\sigma(\bk)-\sigma(\bk-\be_v)$ in place of $\Delta_v f_x(\bk)$; see
Figure~\ref{fig:swap}.

It will be convenient to write
\begin{equation}\label{eq:g}
g_x(\bk)=f_x(\bk)-\sum_{v\in V}(k_v-1)\,\Delta_v f_x(\bk),
\end{equation}
so that $g_x\ge 0$ by Lemma~\ref{lem:self}. Note that $g_x(\bone)=f_x(\bone)$
is the expected cover time of $X$, which is at least $|V|-1\ge 1$.

\section{Proofs of the theorems}\label{sec:proofs}

By Proposition~\ref{prop:clock}, the expectations in
Theorems~\ref{thm:discrete} and~\ref{thm:cont} are of the form
$\E[f_x(\bK)]$ divided by the parameter, where the coordinates of
$\bK-\bone$ are independent binomial or Poisson variables. The next lemma
shows how such an expectation changes with the parameter.

\begin{lemma}\label{lem:diff}
Let $\bK(s)=(K_v(s))_{v\in V}$ be a random vector with independent
coordinates, and suppose that one of the following holds.
\begin{itemize}
\item[\textup{(a)}] $K_v(s)-1$ is binomial with parameters $m_v$ and $s$,
where $0<s<1$ and the $m_v$ are nonnegative integers.
\item[\textup{(b)}] $K_v(s)-1$ is Poisson with mean $s\lambda_v$, where $s>0$
and $\lambda_v>0$.
\end{itemize}
Let $F(s)=\E[f_x(\bK(s))]$. Then
\begin{equation}\label{eq:deriv}
sF'(s)=\E\Bigl[\,\sum_{v\in V}\bigl(K_v(s)-1\bigr)\,\Delta_v f_x(\bK(s))\Bigr],
\end{equation}
and consequently
\begin{equation}\label{eq:resid}
F(s)-sF'(s)=\E[g_x(\bK(s))]\ \ge\ 0 .
\end{equation}
\end{lemma}

\begin{proof}
Let $p_v(j;s)=\P(K_v(s)=j)$ for $j\ge 1$. In both cases a direct computation
gives
\begin{equation}\label{eq:pmf}
s\,\frac{\partial}{\partial s}\,p_v(j;s)=(j-1)\,p_v(j;s)-j\,p_v(j+1;s),
\qquad j\ge 1 .
\end{equation}
Since $F(s)=\sum_{\bk\in\N^V}f_x(\bk)\prod_{u\in V}p_u(k_u;s)$, we can
differentiate the product one factor at a time and use \eqref{eq:pmf}. This
gives
\[
sF'(s)=\sum_{v\in V}\ \sum_{\bk\in\N^V}f_x(\bk)
\bigl[(k_v-1)\,p_v(k_v;s)-k_v\,p_v(k_v+1;s)\bigr]\prod_{u\neq v}p_u(k_u;s).
\]
In the terms that contain $p_v(k_v+1;s)$ we now replace $\bk$ by
$\bk-\be_v$, and find that
\[
sF'(s)=\sum_{v\in V}\ \sum_{\bk:\,k_v\ge 2}(k_v-1)
\bigl[f_x(\bk)-f_x(\bk-\be_v)\bigr]\prod_{u\in V}p_u(k_u;s),
\]
which is \eqref{eq:deriv}. In case (a) all the sums are finite. In case (b)
the differentiation under the sum and the rearrangement are justified by the
bound \eqref{eq:linear} and the rapid decay of the Poisson weights, which is
locally uniform in $s$. Finally, \eqref{eq:resid} follows from
\eqref{eq:deriv}, the definition \eqref{eq:g} and Lemma~\ref{lem:self}.
\end{proof}

\begin{proof}[Proof of Theorem~\ref{thm:discrete}]
For $0<q<1$ let $\bK(q)$ be as in Proposition~\ref{prop:clock}(i), so that
Lemma~\ref{lem:diff} applies in case (a) with $s=q$ and $m_v=L_v-1$. By
\eqref{eq:clock-d} we have $\E_x[\tau_{\bL}(q)]=F(q)/q$, and therefore
\eqref{eq:resid} gives
\begin{equation}\label{eq:dq}
\frac{d}{dq}\,\E_x[\tau_{\bL}(q)]=\frac{qF'(q)-F(q)}{q^2}
=-\frac{\E[g_x(\bK(q))]}{q^2}\ \le\ 0,\qquad 0<q<1 .
\end{equation}
To see that the derivative is strictly negative, recall that $g_x\ge 0$ and
that $g_x(\bone)=f_x(\bone)\ge 1$. Since $\P(\bK(q)=\bone)=(1-q)^m$ with
$m=\sum_{v\in V}(L_v-1)$, it follows from \eqref{eq:dq} that
\[
\frac{d}{dq}\,\E_x[\tau_{\bL}(q)]\ \le\ -\frac{(1-q)^m f_x(\bone)}{q^2}\ <\ 0,
\qquad 0<q<1 .
\]
So $q\mapsto\E_x[\tau_{\bL}(q)]$ is strictly decreasing on $(0,1)$. It is also
continuous on $(0,1]$, since by \eqref{eq:clock-d} the function
$q\,\E_x[\tau_{\bL}(q)]$ is a polynomial in $q$. Hence it is strictly
decreasing on $(0,1]$.

For the last assertion, fix $0<q'<q\le 1$ and let $x^*$ be a state that
maximizes $\E_x[\tau_{\bL}(q)]$ over $x\in V$. Then
\[
\max_{x\in V}\E_x[\tau_{\bL}(q')]\ \ge\ \E_{x^*}[\tau_{\bL}(q')]
\ >\ \E_{x^*}[\tau_{\bL}(q)]=\max_{x\in V}\E_x[\tau_{\bL}(q)] . \qedhere
\]
\end{proof}

\begin{proof}[Proof of Theorem~\ref{thm:cont}]
For $c>0$ let $\bK(c)$ be as in Proposition~\ref{prop:clock}(ii). Now
Lemma~\ref{lem:diff} applies in case (b) with $s=c$ and
$\lambda_v=\gamma a_v$, and \eqref{eq:clock-c} says that
$\E_x[\theta_{\ba}(c)]=F(c)/(c\gamma)$. As in the previous proof,
\[
\frac{d}{dc}\,\E_x[\theta_{\ba}(c)]=-\frac{\E[g_x(\bK(c))]}{c^2\gamma}
\ \le\ -\frac{f_x(\bone)}{c^2\gamma}\exp\Bigl(-c\gamma\sum_{v\in V}a_v\Bigr)\ <\ 0
\]
for every $c>0$, where we used that
$\P(\bK(c)=\bone)=\exp(-c\gamma\sum_{v}a_v)$. The statement about the maximum
over $x$ follows as before.
\end{proof}

\section{Examples}\label{sec:examples}

In this section we show that $\tau_{\bL}(q)$ is not stochastically monotone in
$q$, and that Theorems~\ref{thm:discrete} and~\ref{thm:cont} fail for
speed-ups that are not uniform. Two states are enough for all of this, so we
let $V=\{A,B\}$, except at the end of Section~\ref{sec:nodom}.

\subsection{No stochastic monotonicity}\label{sec:nodom}

Let $P$ be the transition matrix of the chain that alternates between $A$ and
$B$. Start at $A$ and take $L_A=3$ and $L_B=1$. For $q=1$ the chain follows the
path $ABABA$, and $\tau_{\bL}(1)=4$. For $q<1$ the lazy chain follows the path
$AAAB$ with probability $(1-q)^2q$, and then $\tau_{\bL}(q)=3$. So
\[
\P_A\bigl(\tau_{\bL}(q)\le 3\bigr)>0=\P_A\bigl(\tau_{\bL}(1)\le 3\bigr),
\]
and $\tau_{\bL}(q)$ does not stochastically dominate $\tau_{\bL}(1)$. In
particular, there is no coupling of the two chains under which
$\tau_{\bL}(q)\ge\tau_{\bL}(1)$ almost surely. The expectations are of course
ordered. Here
$f_A(\bk)=2(k_A-1)$ if $k_A\ge 2$ and $k_B=1$, and $f_A(\bone)=1$, so
Proposition~\ref{prop:clock} gives
\[
\E_A[\tau_{\bL}(q)]=\frac{(1-q)^2+4q(1-q)+4q^2}{q}=q+2+\frac1q .
\]

The same thing happens when all the requirements are equal. For instance,
consider simple random walk on a path with three vertices, started at an
endpoint, and let $L_v=2$ for all $v$. The walk is at the middle vertex at
every odd time, so it needs the even times $0,2,4,6$ in order to visit each
endpoint twice, and its $2$-cover time is at least $6$. The lazy walk, on the
other hand, can finish at time $5$ by holding once at each vertex.

\subsection{Holding probabilities that depend on the state}\label{sec:state}

Consider the chain on $\{A,B\}$ that jumps from $A$ to $B$ with probability
$\alpha$ and from $B$ to $A$ with probability $\beta$, and otherwise stays
where it is. Let $\tau$ be the first time by which both states have been
visited at least twice. We claim that
\begin{equation}\label{eq:two-state}
\E_A[\tau]=1-\alpha+\frac{1+\beta}{\alpha}+\frac{\alpha}{\beta}.
\end{equation}
To see this, consider the first step. With probability $1-\alpha$ the chain
holds at $A$. It then takes $1/\alpha$ steps on average to reach $B$, and one
step later the chain either has made its second visit to $B$, or is back at
$A$ (with probability $\beta$) and needs another $1/\alpha$ steps on average
to return to $B$. In this case the expected remaining time after the first
step is $1+(1+\beta)/\alpha$. With probability $\alpha$ the chain jumps to
$B$ at the first step. One step later one of the two states has been visited
twice, and the expected additional time needed for the other one is $1/\beta$
if the chain held at $B$ and $1/\alpha$ if it jumped back to $A$. This gives
an expected remaining time of $1+(1-\beta)/\beta+\beta/\alpha$. Hence
\[
\E_A[\tau]=1+(1-\alpha)\Bigl(1+\frac{1+\beta}{\alpha}\Bigr)
+\alpha\Bigl(\frac1\beta+\frac{\beta}{\alpha}\Bigr),
\]
which simplifies to \eqref{eq:two-state}. By symmetry, $\E_B[\tau]$ is
obtained by exchanging $\alpha$ and $\beta$.

Now take $(\alpha,\beta)=(1/4,1/2)$, so that $\E_A[\tau]=29/4$ and
$\E_B[\tau]=5$. If $\beta$ is raised to $3/4$, these become $97/12$ and
$59/12$. So the expected time from $A$, which is also the larger of the two,
goes up. This is not very surprising, since leaving $B$ more quickly makes it
harder to collect visits there. However, the same can happen when the chain is
sped up at both states: for $(\alpha,\beta)=(3/10,1)$ we get
$\E_A[\tau]=23/3>29/4$ and $\E_B[\tau]=139/30$, so the larger of the two
expectations increases again.

\subsection{Holding probabilities that depend on time}\label{sec:time}

The holding probability must also be constant in time. Consider again the
chain on $\{A,B\}$ started at $A$, with $L_A=L_B=2$, but suppose now that the
step from time $t-1$ to time $t$ is a jump to the other state with probability
$q_t$ and a hold otherwise, where
\[
q_1=\frac14,\qquad q_2=\frac34,\qquad q_3=d,\qquad q_t=\frac12\ \ (t\ge 4).
\]
Clearly $\tau\ge 3$. The possible paths up to time $2$, their probabilities
and the corresponding conditional expectations of $\tau-3$ are as follows.
\begin{center}
\renewcommand{\arraystretch}{1.2}
\begin{tabular}{l|cccc}
$Y_0Y_1Y_2$ & $AAA$ & $AAB$ & $ABB$ & $ABA$\\ \hline
probability & $3/16$ & $9/16$ & $1/16$ & $3/16$\\
$\E[\tau-3\mid Y_0Y_1Y_2]$ & $4-2d$ & $2d$ & $2-2d$ & $2-2d$
\end{tabular}
\end{center}
For example, after $AAB$ only one more visit to $B$ is needed. With
probability $1-d$ the chain holds at the third step and $\tau=3$. Otherwise it
jumps to $A$, and then it needs two more steps on average to return to $B$.
The other entries are found in the same way. Therefore
\[
\E_A[\tau]=3+\frac{3(4-2d)+9\cdot 2d+(2-2d)+3(2-2d)}{16}=\frac{17+d}{4},
\]
which is increasing in $d$. By symmetry the expected time is the same when the
chain starts at $B$.

\subsection{Jump rates increased by different factors}\label{sec:cont}

Finally we give a continuous-time example in which all the jump rates are
increased, but not by the same factor. Consider the chain on $\{A,B\}$ that
jumps from $A$ to $B$ at rate $r_A$ and from $B$ to $A$ at rate $r_B$. Start
at $A$, and let $\theta$ be the first time at which the chain has spent at
least one unit of time in each state. Denote by $J_A$ and $J_B$ the numbers of
jumps out of $A$ and out of $B$ before time $\theta$. The number of jumps out
of $A$ by time $t$, minus $r_A$ times the time spent at $A$ by time $t$, is a
martingale, and by optional stopping the expected time spent at $A$ before
$\theta$ is $\E_A[J_A]/r_A$. The same holds for $B$, and so
\begin{equation}\label{eq:theta-two}
\E_A[\theta]=\frac{\E_A[J_A]}{r_A}+\frac{\E_A[J_B]}{r_B}.
\end{equation}
Let $M_A$ be the number of sojourns at $A$ that end before the time spent at
$A$ reaches $1$, and define $M_B$ in the same way. Then $M_A$ and $M_B$ are
independent Poisson variables with means $r_A$ and $r_B$. The chain alternates
between sojourns at $A$ and at $B$, beginning with $A$, and $\theta$ falls in
the $(M_A+1)$-st sojourn at $A$ or in the $(M_B+1)$-st sojourn at $B$,
whichever comes later. It follows that
\[
J_A=\max\{M_A,\,M_B+1\}\qquad\text{and}\qquad J_B=\max\{M_A,\,M_B\}.
\]
If $r_A=r_B=1$, then \eqref{eq:theta-two} gives
$\E_A[\theta]\le\E[M_A+M_B+1]+\E[M_A+M_B]=5$. If $(r_A,r_B)=(2,10)$, it gives
\[
\E_A[\theta]\ \ge\ \frac{\E[M_B+1]}{2}+\frac{\E[M_B]}{10}=\frac{13}{2}.
\]
(Numerically, the two expectations are about $3.70$ and $6.50$.) So
$\E_A[\theta]$ increases when the rates are changed from $(1,1)$ to $(2,10)$,
although both of them go up. The common factor $c$ in Theorem~\ref{thm:cont}
cannot be replaced by factors that depend on the state.

\section*{Acknowledgments}

The research of Y.~Peres was supported by the National Natural Science
Foundation of China, RFIS grant No.~W2531011.

The proofs of the theorems are due to the authors. Chatgpt 5.6 was used to explore prior work on multiple cover times; Chatgpt 6 and Claude opus 5.5 were used to generate examples and to polish the exposition.

\end{document}